\documentclass[11pt]{amsart}
\usepackage[T1]{fontenc}
\usepackage[utf8]{inputenc}
\usepackage{lmodern,amsmath,amssymb,amsthm,mathtools,mathrsfs}
\usepackage[margin=1.12in]{geometry}
\usepackage{microtype,booktabs,xcolor}
\usepackage[colorlinks=true,linkcolor=blue!50!black,citecolor=blue!50!black,urlcolor=blue!50!black]{hyperref}
\numberwithin{equation}{section}
\newtheorem{theorem}{Theorem}[section]
\newtheorem{proposition}[theorem]{Proposition}
\newtheorem{lemma}[theorem]{Lemma}
\newtheorem{corollary}[theorem]{Corollary}
\theoremstyle{definition}
\newtheorem{definition}[theorem]{Definition}
\newtheorem{example}[theorem]{Example}
\theoremstyle{remark}
\newtheorem{remark}[theorem]{Remark}
\newcommand{\K}{\mathbb K}
\newcommand{\F}{\mathbb F}
\newcommand{\A}{\mathcal A}
\newcommand{\M}{\mathcal M}
\newcommand{\Der}{\operatorname{Der}}
\newcommand{\comp}{\mathscr C_G}
\newcommand{\Sep}{\mathscr S}
\newcommand{\eps}{\varepsilon}

\newcommand{\dd}{\partial}
\newcommand{\Syz}{\operatorname{Syz}}
\newcommand{\diag}{\operatorname{diag}}
\hypersetup{pdftitle={Logarithmic Derivations of Graphic Monomial Arrangements and q-Deformations}}
\title[Graphic monomial arrangements and q-deformations]{Logarithmic Derivations of Graphic Monomial Arrangements and \(q\)-Deformations}
\author{Tongyu Nian}
\address{The University of Osaka, Japan}
\date{}
\begin{document}
\begin{abstract}
We construct finite generating sets for the modules of logarithmic
derivations of graphic monomial arrangements and $q$-deformations of graphic
arrangements. We first recall M\"uhlherr's separator-based
$\A$-derivations and the descending-chain construction of finite generating
sets for graphic arrangements. The substitution $y_i=x_i^r$, together with
multiplication of the $i$th coefficient by $x_i$, induces a base-change
isomorphism that transfers these generating sets to graphic monomial
arrangements. Over $\F_q$, the remaining hyperplanes of the $q$-deformation
are incorporated by the relative syzygy method of Barakat and Cuntz.
The construction applies to intermediate derivation modules that need not
be free. We also describe low-degree derivations, prove that base
change preserves minimal homogeneous generating sets, and study the
highest degree in the derivation degree sequence. Base change transfers
known lower bounds for graphic arrangements to graphic monomial
arrangements, while the finite generating sets give upper bounds.
\end{abstract}
\maketitle

\section{Introduction}\label{sec:introduction}
The module of logarithmic derivations of a hyperplane arrangement relates
its defining equations to its combinatorics. For graphic arrangements,
freeness has a graph-theoretic characterization: the arrangement is free
if and only if the graph is chordal \cite{ER94,OT92}. Explicit generating sets
are more difficult to describe in the nonfree case.
M\"uhlherr \cite{Muhlherr25} addresses this problem by introducing
\emph{separator-based $\A$-derivations}. This construction gives a
generating family indexed by minimal separators and auxiliary polynomials.
Descending chains then reduce this family to a finite generating set.
These results apply to every connected graph and provide the starting
point of the present paper.

The role of separators reflects a broader connection between graph
connectivity and logarithmic derivations. Burity and Toh\u{a}neanu study
this connection through Jacobian relations \cite{BT21}, while Wakefield
studies derivation degree sequences beyond the free case
\cite{Wakefield19}. Abe, K\"uhne, M\"ucksch, and M\"uhlherr characterize
weakly chordal graphs by the condition that the corresponding derivation
module has projective dimension at most one \cite{AKMM25}.
Related questions concern MAT-free, accurate, and flag-accurate
arrangements \cite{TT23,MR21,MRT24}. M\"uhlherr's explicit generators
also arise in the study of likelihood correspondences \cite{KKMSW24}.

Graphic monomial arrangements, introduced in \cite[Section~5]{Nian26},
replace the equation $y_i-y_j=0$ attached to an edge by the equations
$x_i-\zeta^a x_j=0$, where $\zeta$ is a primitive $r$th root of unity,
and include all coordinate hyperplanes. We show that their derivation
modules are obtained from those of graphic arrangements by base
change. More precisely, for $R=\K[y_1,\ldots,y_\ell]$ and
$S=\K[x_1,\ldots,x_\ell]$, the map $R\to S$, $y_i\mapsto x_i^r$, induces
an isomorphism
\[
 S\otimes_R D_R(\A(G))\longrightarrow D_S(\M(G,r)),\qquad
 1\otimes\sum_i h_i(y)\partial_{y_i}
 \longmapsto\sum_i x_i h_i(x^r)\partial_{x_i}.
\]
It sends a homogeneous derivation of polynomial degree $d$ to one of
degree $rd+1$. In particular, it transfers M\"uhlherr's separator-based
generators and descending-chain construction to graphic monomial
arrangements.

Over a finite field $\F_q$, the arrangement $\M(G,q-1)$ is a
subarrangement of the $q$-deformation $\A_G^q$ introduced by
Nian, Tsujie, Uchiumi, and Yoshinaga \cite{NTUY26}. The additional
hyperplanes have defining forms whose supports are cliques of size at
least three. Starting with generators of $D_S(\M(G,q-1))$, we impose
these additional logarithmic conditions by computing relative syzygies.
This is an application of the method of Barakat and Cuntz
\cite[\S6.1, equation (6.1)]{BC12}. We describe the construction using a
map to a direct sum of cyclic quotient modules, prove that its kernel
projects onto $D_S(\A_G^q)$, and illustrate the construction for $K_3$
over $\F_2$.

The paper is organized as follows. Section~\ref{sec:graphic} reviews
separator-based $\A$-derivations and proves the descending-chain reduction
and the resulting finite generation statement. Section~\ref{sec:monomial}
establishes the base-change theorem, transfers the finite generating sets
to graphic monomial arrangements, and describes their low-degree
components. Section~\ref{sec:monomial-invariants} proves that base change
preserves minimal homogeneous generating sets and derives upper and lower
bounds for the highest degree in the derivation degree sequence of a
graphic monomial arrangement. Section~\ref{sec:q} treats
$q$-deformations over $\F_q$ by relative syzygies and illustrates the
construction for $K_3$ over $\F_2$. Section~\ref{sec:q-minimality}
studies possible loss of minimality under projection to $D_S(\A_G^q)$ and
gives a necessary and sufficient condition for its preservation.
Finally, Section~\ref{sec:conclusion} discusses open questions and
connections with related areas.

\section{Graphic arrangements and separator-based derivations}\label{sec:graphic}
\subsection{Graphs and separators}
Unless otherwise stated, let $G=([\ell],E)$ be a finite simple connected graph on
$[\ell]=\{1,\ldots,\ell\}$ with $\ell\ge2$. For $U\subseteq[\ell]$, let
$G-U$ be the induced subgraph on $[\ell]\setminus U$, and for
$W\subseteq[\ell]$, let $G[W]$ be the induced subgraph on $W$.
Write $N_G(v)$ for the neighborhood of a vertex $v\in[\ell]$, and use the
external-neighborhood convention
$N_G(U)=\bigl(\bigcup_{v\in U}N_G(v)\bigr)\setminus U$ for
$U\subseteq[\ell]$. Let $\comp(U)$ denote the set of
connected components of $G-U$, identified with their vertex sets.

A subset $T\subseteq[\ell]\setminus\{u,v\}$ is a
\emph{minimal $(u,v)$-separator} if $u$ and $v$ lie in different connected
components of $G-T$ and no proper subset of $T$ separates $u$ and $v$. A
subset $T\subseteq[\ell]$ is a \emph{minimal separator} if it is a minimal
$(u,v)$-separator for some pair $\{u,v\}$; denote the set of all minimal
separators of $G$ by $\Sep(G)$. Following \cite{Diestel18,Muhlherr25},
minimality is understood with respect to inclusion for a fixed pair
$\{u,v\}$; it does not require minimum cardinality.

Let $\kappa(G)$ be the vertex connectivity of $G$, with
$\kappa(K_\ell)=\ell-1$. Recall that $G$ is $k$-connected if $\ell>k$ and
deleting fewer than $k$ vertices leaves a connected graph; when $G$ is
connected and noncomplete, $\kappa(G)=\min_{T\in\Sep(G)}|T|$. Set
\[
 c(G)=\max\{|W|:G[W]\text{ is complete}\},\qquad
 t_{\max}(G)=\max\{|T|:T\in\Sep(G)\},
\]
with $t_{\max}(G)=0$ when $\Sep(G)=\varnothing$.

\subsection{Arrangements and derivations}
Put $R=\K[y_1,\ldots,y_\ell]$ and $S=\K[x_1,\ldots,x_\ell]$, where $\K$ is a
field. Write $\Der_\K(P)$ for the $P$-module of $\K$-linear derivations
of a polynomial ring $P$. For a central hyperplane arrangement $\A$ in $\K^\ell$ over a standard
graded polynomial ring $P\in\{R,S\}$, choose a defining linear form
$\alpha_H\in P_1\setminus\{0\}$ for each $H\in\A$ and write
\[
 D_P(\A)=\{\theta\in\Der_\K(P):
       \theta(\alpha_H)\in\alpha_HP\text{ for every }H\in\A\}.
\]
Equivalently, $\theta(Q(\A))\in Q(\A)P$, where
$Q(\A)=\prod_{H\in\A}\alpha_H$ is the defining polynomial of $\A$.
Throughout, we use \emph{polynomial degree}: a derivation
$\sum_{i=1}^\ell f_i\partial_{x_i}$ is homogeneous of degree $d$ if each
nonzero coefficient $f_i$ is homogeneous of degree $d$ (so $\partial_{x_i}$
has degree $0$). Set $P_d=0$ for $d<0$, and write
$D_P(\A)_{<a}=\bigoplus_{d<a}D_P(\A)_d$.

The graphic arrangement of $G$ is
$\A(G)=\{y_i-y_j=0:\{i,j\}\in E\}$. Define
\[
 \eps_m=\sum_{i=1}^\ell y_i^m\partial_{y_i}\quad(m\ge0),\qquad
 \theta_a=\sum_{i=1}^\ell x_i^a\partial_{x_i}\quad(a\ge0),
\]
so $\eps_0$ is the translation derivation and $\theta_1$ is the Euler
derivation. Let $\mathfrak m_P=\bigoplus_{d>0}P_d$ denote the homogeneous
maximal ideal of $P\in\{R,S\}$, so $\mathfrak m_R=(y_1,\ldots,y_\ell)$ and
$\mathfrak m_S=(x_1,\ldots,x_\ell)$. A homogeneous generating set of a
finitely generated graded $P$-module $M$ is minimal if and only if its
images form a $\K$-basis of $M/\mathfrak m_P M$.

Saito's criterion \cite{Saito80,OT92} states that $\ell$ derivations
in $D_P(\A)$ form a free $P$-basis if and only if the determinant of their
coefficient matrix is a nonzero scalar multiple of $Q(\A)$. When $D_P(\A)$ is
free with a homogeneous basis of degrees $d_1,\ldots,d_\ell$, the
arrangement $\A$ is called \emph{free} with \emph{exponents}
$\exp(\A)=(d_1,\ldots,d_\ell)$. For $K_\ell$, the Vandermonde determinant
shows that $\eps_0,\ldots,\eps_{\ell-1}$ form a free $R$-basis of
$D_R(\A(K_\ell))$.

\begin{remark}[Saito's criterion over an arbitrary field]
The sufficiency of the determinant condition holds over an arbitrary
field. For completeness, we recall the algebraic argument.
Suppose \(\delta_1,\ldots,\delta_\ell\in D_S(\A)\) have coefficient matrix
\(B\) satisfying \(\det B=c\,Q(\A)\) for some \(c\in\K^\times\), where
\(Q(\A)=\prod_{H\in\A}\alpha_H\) is a product of pairwise nonassociate
defining linear forms. Given any \(\theta\in D_S(\A)\), Cramer's rule over
the fraction field of \(S\) writes \(\theta=\sum_{i=1}^\ell b_i\delta_i\)
with \(b_i=\det B_i/\det B\), where \(B_i\) is obtained from \(B\) by
replacing its \(i\)th column with the coefficient vector of \(\theta\). For
each \(H=\ker\alpha_H\in\A\), the coefficient row of \(\alpha_H\) is a
nonzero constant vector whose product with every column of \(B_i\) vanishes
modulo \(\alpha_H\) by logarithmicity. Over the fraction field of the
integral domain \(S/(\alpha_H)\), the columns of \(B_i\bmod\alpha_H\) are
therefore linearly dependent, so \(\det B_i\equiv 0\pmod{\alpha_H}\), i.e.,
\(\alpha_H\mid\det B_i\). Since the linear forms \(\alpha_H\) are pairwise
nonassociate primes in \(S\), their product \(Q(\A)\) divides \(\det B_i\).
Hence each \(b_i\) lies in \(S\), proving generation, while \(\det B\ne0\)
proves linear independence over \(S\).
\end{remark}

\subsection{Separator-based $\A$-derivations}
For $T\in\Sep(G)$, $C\in\comp(T)$, and $p(y_1,\ldots,y_\ell;z)\in R[z]$,
define
\begin{equation}\label{eq:graphic-separator}
 \eps_C^{T,p}=\sum_{i\in C}\prod_{t\in T}(y_i-y_t)\,
             p(y_1,\ldots,y_\ell;y_i)\partial_{y_i},
 \qquad \eps_C^T=\eps_C^{T,1},
\end{equation}
where the coefficients of $p$ may depend on all variables $y_1,\ldots,y_\ell$.
The derivation $\eps_C^T$ is M\"uhlherr's separator-based
$\A$-derivation; $\eps_C^{T,p}$ is its polynomially weighted version.
We distinguish derivations over $R$ from those over $S$ by writing
$\eps$ and $\theta$, respectively. In this notation, M\"uhlherr's
generation theorem takes the following form.

\begin{theorem}[{\cite[Proposition~3.7]{Muhlherr25}}]\label{thm:graphic-input}
For a connected graph $G$,
\[
 D_R(\A(G))=\left\langle\eps_m,\eps_C^{T,p}:
 m\ge0,\ T\in\Sep(G),\ C\in\comp(T),\ p\in R[z]\right\rangle_R.
\]
\end{theorem}

For $T\subseteq[\ell]$, write $P_T(z)=\prod_{t\in T}(z-y_t)$.
We extend the definition to any nonempty subset $U\subseteq[\ell]$ satisfying
$U\cap T=\varnothing$ and $N_G(U)\subseteq T$ (equivalently, $U$ is a union
of connected components of $G-T$), defining $\eps_U^{T,p}$ by
\eqref{eq:graphic-separator} with $C$ replaced by $U$.

\begin{lemma}[Separator-based $\A$-derivations]\label{lem:separator-log}
For every pair $(U,T)$ as above and every $p\in R[z]$, the derivation
$\eps_U^{T,p}$ belongs to $D_R(\A(G))$. In particular,
$\eps_U^T$ is homogeneous of degree $|T|$.
\end{lemma}
\begin{proof}
Let $\{i,j\}\in E$. If neither endpoint lies in $U$, then
$\eps_U^{T,p}(y_i-y_j)=0$. If $i\in U$ and $j\notin U$, then
$j\in N_G(U)\subseteq T$, and the coefficient $P_T(y_i)p(y;y_i)$ is
divisible by $y_i-y_j$. The case $j\in U$, $i\notin U$ is symmetric.
If both endpoints lie in $U$, set $F(z)=P_T(z)p(y;z)\in R[z]$. Then
\[
 \eps_U^{T,p}(y_i-y_j)=F(y_i)-F(y_j)\in(y_i-y_j).
\]
The identity $F(a)-F(b)\in(a-b)$ is valid over any commutative
coefficient ring. It therefore applies over $R$, even when the
coefficients of $p$ involve $y_i$ and $y_j$.
\end{proof}

\subsection{Descending chains}
Fix $T\in\Sep(G)$ and $C=\{v_1,\ldots,v_m\}\in\comp(T)$ with an arbitrary
ordering of its vertices. Define
\begin{equation}\label{eq:chain}
 C_i=\{v_1,\ldots,v_i\},\qquad
 T_i=\left(\bigcup_{j=1}^iN_G(v_j)\right)\setminus C_i
 \qquad(1\le i\le m).
\end{equation}
Following \cite{Muhlherr25}, we call $(T_i,C_i)_{1\le i\le m}$ a
\emph{descending chain} of $(T,C)$. Thus $T_i=N_G(C_i)$ is the external
neighborhood of $C_i$. Although $C_i$ need not be connected, the
associated derivation is logarithmic by Lemma~\ref{lem:separator-log}.
Moreover,
\begin{equation}\label{eq:boundary-inclusion}
 T_{i-1}\subseteq T_i\cup\{v_i\}\quad(2\le i\le m),\qquad
 T_m=N_G(C)\subseteq T.
\end{equation}
Indeed, for the first inclusion, any neighbor of $C_{i-1}$ outside $C_{i-1}$
is either $v_i$ itself or lies outside $C_i$ and remains a neighbor of $C_i$.
The second inclusion follows since $C$ is a connected component of $G-T$.
The inclusion $N_G(C)\subseteq T$ is strict precisely when $C$ is not a
full component of $G-T$, that is, when some vertex of $T$ has no neighbor
in $C$.

\begin{lemma}[Descending-chain reduction; cf.~\cite{Muhlherr25}]\label{lem:chain}
The derivations $\eps_{C_i}^{T_i}$ ($1\le i\le m$) generate $\eps_C^{T,p}$
over $R$ for all $p\in R[z]$.
\end{lemma}
\begin{proof}
We prove by induction on $i\in\{1,\ldots,m\}$ the stronger claim that
$\eps_{C_i}^{T_i,p}$ lies in the $R$-span of
$\eps_{C_1}^{T_1},\ldots,\eps_{C_i}^{T_i}$ for every $p\in R[z]$. For $i=1$,
we have $\eps_{C_1}^{T_1,p}=p(y_1,\ldots,y_\ell;y_{v_1})\eps_{C_1}^{T_1}$.
For $i>1$, divide $p(z)-p(y_{v_i})$ by $z-y_{v_i}$ in $R[z]$ to write
$p(z)-p(y_{v_i})=(z-y_{v_i})q(z)$ with $q\in R[z]$. The difference
\[
 \eps_{C_i}^{T_i,p}-p(y_{v_i})\eps_{C_i}^{T_i}
\]
has zero coefficient at $\partial_{y_{v_i}}$, while its coefficient at
$\partial_{y_{v_j}}$ for $v_j\in C_{i-1}$ is
$P_{T_i}(y_{v_j})(y_{v_j}-y_{v_i})q(y_{v_j})$. By
\eqref{eq:boundary-inclusion}, every linear factor of $P_{T_{i-1}}(z)$
divides $P_{T_i}(z)(z-y_{v_i})$ in $R[z]$, so
\[
 q'(z)=\frac{P_{T_i}(z)(z-y_{v_i})}{P_{T_{i-1}}(z)}\,q(z)
\]
is a well-defined polynomial in $R[z]$, and
$\eps_{C_i}^{T_i,p}-p(y_{v_i})\eps_{C_i}^{T_i}=\eps_{C_{i-1}}^{T_{i-1},q'}$.
The induction hypothesis therefore completes the inductive step.

At $i=m$, the inclusion $T_m\subseteq T$ gives
\[
 \eps_C^{T,p}=\eps_{C_m}^{T_m,\,P_{T\setminus T_m}p},
\]
which reduces the assertion to the case already proved.
\end{proof}

\begin{theorem}[Finite generators for a graphic arrangement]\label{thm:graphic-finite}
Let $G$ be connected and noncomplete, and put $\kappa=\kappa(G)$.
For every $T\in\Sep(G)$ and $C\in\comp(T)$, choose an ordering of
$C$ and the corresponding descending chain \eqref{eq:chain}. Then
\begin{equation}\label{eq:graphic-finite}
 \mathcal E_G=
 \{\eps_m:0\le m<\kappa\}\cup
 \bigcup_{\substack{T\in\Sep(G)\\ C\in\comp(T)}}
       \{\eps_{C_i}^{T_i}:1\le i\le |C|\}
\end{equation}
is a finite homogeneous generating set of $D_R(\A(G))$.
For $G=K_\ell$, a free basis is $\eps_0,\ldots,\eps_{\ell-1}$.
\end{theorem}
\begin{proof}
By Lemma~\ref{lem:chain}, the chain derivations
$\eps_{C_i}^{T_i}\in D_R(\A(G))$ generate all separator-based derivations
$\eps_C^{T,p}$. Since $G$ is noncomplete, we may choose a minimal separator
$T\in\Sep(G)$ of size $|T|=\kappa$. Writing
$P_T(z)=z^\kappa+\sum_{j=0}^{\kappa-1}a_jz^j$, we have for every $s\ge0$:
\begin{equation}\label{eq:power-recurrence}
 \sum_{C\in\comp(T)}\eps_C^{T,z^s}
 =\sum_{i=1}^{\ell}P_T(y_i)y_i^s\partial_{y_i}
 =\eps_{\kappa+s}+\sum_{j=0}^{\kappa-1}a_j\eps_{j+s},
\end{equation}
where the terms indexed by $i\in T$ vanish since $P_T(y_i)=0$. At $s=0$,
the left-hand side of \eqref{eq:power-recurrence} lies in the $R$-span of the
chain derivations. Since $\eps_0,\ldots,\eps_{\kappa-1}$ belong to
$\mathcal E_G$, solving for $\eps_\kappa$ shows that
$\eps_\kappa\in\langle\mathcal E_G\rangle_R$.
Proceeding by induction on $s\ge0$, every index $j+s$ on the right-hand
side of \eqref{eq:power-recurrence} satisfies $j+s<\kappa+s$, so all
derivations $\eps_m$ ($m\ge0$) are generated. By
Theorem~\ref{thm:graphic-input}, the corresponding derivations $\eps_m$
($0\le m<\kappa$) and $\eps_{C_i}^{T_i}$ ($1\le i\le |C|$) generate
$D_R(\A(G))$, which proves \eqref{eq:graphic-finite}.
For $G=K_\ell$, the assertion follows from the Vandermonde basis.
\end{proof}

This is the finite-generation construction of \cite{Muhlherr25}.
The recurrence uses a separator of cardinality exactly $\kappa(G)$;
the assertion that $G$ is $k$-connected for some smaller $k$ does not
suffice to replace $\kappa(G)$ by $k$ in \eqref{eq:graphic-finite}.
The complete graph is treated separately since it has no minimal
separator.

\section{Graphic monomial arrangements and base change}\label{sec:monomial}
\subsection{The base-change isomorphism}
Fix an integer $r\ge1$ and assume that $\K$ contains a \emph{primitive} $r$th
root of unity $\zeta$. In particular, $\operatorname{char}\K$ does not
divide $r$, and the linear forms $x_i-\zeta^a x_j$ ($0\le a<r$) defined
below are pairwise distinct.

\begin{definition}[{\cite[Definition~5.1]{Nian26}}]
The graphic monomial arrangement is
\[
 \M(G,r)=\{x_i=0:i\in[\ell]\}
 \cup\{x_i-\zeta^a x_j=0:\{i,j\}\in E,\ 0\le a<r\}.
\]
Up to a nonzero scalar, its defining polynomial is
\[
 Q(\M(G,r))=\left(\prod_{i=1}^\ell x_i\right)
                    \prod_{\{i,j\}\in E}(x_i^r-x_j^r).
\]
\end{definition}

Embed $R$ into $S$ via the $\K$-algebra homomorphism
$\varphi_r\colon R\hookrightarrow S$ defined by $\varphi_r(y_i)=x_i^r$.
Throughout, we use multi-index notation
$x^a=x_1^{a_1}\cdots x_\ell^{a_\ell}$ and $|a|=a_1+\cdots+a_\ell$ for
$a=(a_1,\ldots,a_\ell)\in\mathbb Z_{\ge0}^\ell$, and write
$h(x^r)=h(x_1^r,\ldots,x_\ell^r)$ for $h\in R$. Viewed as an $R$-module via
$\varphi_r$, the ring $S$ is finite free:
\begin{equation}\label{eq:free-extension}
 S=\bigoplus_{0\le a_1,\ldots,a_\ell<r}R\,x_1^{a_1}\cdots x_\ell^{a_\ell}.
\end{equation}
Indeed, dividing each exponent of a monomial $x_1^{n_1}\cdots x_\ell^{n_\ell}$
by $r$ gives $n_i=rb_i+a_i$ with $0\le a_i<r$, so
\[
 x_1^{n_1}\cdots x_\ell^{n_\ell}
 =x_1^{a_1}\cdots x_\ell^{a_\ell}
                 (x_1^r)^{b_1}\cdots(x_\ell^r)^{b_\ell}.
\]
Distinct residue vectors $a=(a_1,\ldots,a_\ell)\in\{0,\ldots,r-1\}^\ell$
yield disjoint sets of monomials, establishing both existence and uniqueness
of the decomposition \eqref{eq:free-extension}. Thus $S$ is a free
$R$-module of rank $r^\ell$ and is therefore flat over $R$. It is also
faithfully flat: for any $R$-module $N$, the tensor product $S\otimes_RN$
is isomorphic as an $R$-module to a direct sum of $r^\ell$ copies of $N$,
and hence vanishes only if $N=0$.

\begin{lemma}\label{lem:coefficient}
A derivation $\theta=\sum_{i=1}^\ell f_i\partial_{x_i}$ belongs to
$D_S(\M(G,r))$ if and only if $f_i=x_i g_i$ for some $g_i\in S$ and
\begin{equation}\label{eq:edge-difference}
 x_i^r-x_j^r\mid g_i-g_j\qquad\text{for all }\{i,j\}\in E.
\end{equation}
\end{lemma}
\begin{proof}
The coordinate-hyperplane conditions are $\theta(x_i)=f_i\in(x_i)$ for
$i\in[\ell]$, which hold if and only if $f_i=x_i g_i$ for a (unique)
$g_i\in S$. For an edge $\{i,j\}\in E$ and $\alpha=x_i-\zeta^a x_j$,
reducing modulo $\alpha$ yields
\[
 \theta(\alpha)=x_i g_i-\zeta^a x_jg_j
       \equiv\zeta^a x_j(g_i-g_j)\pmod\alpha.
\]
Since $\alpha$ is an irreducible linear polynomial, $S/(\alpha)$ is an
integral domain in which the image of $x_j$ is nonzero. Thus
$\alpha\mid\theta(\alpha)$ if and only if $\alpha\mid g_i-g_j$. By the
primitive-root assumption,
$x_i^r-x_j^r=\prod_{a=0}^{r-1}(x_i-\zeta^a x_j)$ is a product of pairwise
nonassociate irreducible factors. Unique factorization in $S$ implies that
divisibility by each factor $x_i-\zeta^a x_j$ ($0\le a<r$) is equivalent to
divisibility by their product $x_i^r-x_j^r$. This argument uses the
distinct prime factors, without requiring their principal ideals to be
comaximal. The converse follows from the same divisibility equivalences.
\end{proof}

\begin{theorem}[Base change]\label{thm:basechange}
There is an $S$-module isomorphism
\begin{align}
 \Phi_{G,r}:S\otimes_R D_R(\A(G))&\longrightarrow D_S(\M(G,r)),\label{eq:Phi}\\
 s\otimes\sum_{i=1}^\ell h_i(y)\partial_{y_i}
   &\longmapsto s\sum_{i=1}^\ell x_i h_i(x_1^r,\ldots,x_\ell^r)\partial_{x_i}.
 \nonumber
\end{align}
Moreover, if $\eps\in D_R(\A(G))$ is homogeneous of degree $d$, then
$\Phi_{G,r}(1\otimes\eps)$ is homogeneous of degree $rd+1$.
\end{theorem}
\begin{proof}
For $\eps=\sum_{i=1}^\ell h_i\partial_{y_i}\in\Der_\K(R)$, the logarithmic
condition along $\{i,j\}\in E$ is $h_i-h_j\in(y_i-y_j)$. Thus $D_R(\A(G))$
identifies via $\eps\mapsto(h_i)_i$ with the kernel of the $R$-linear map
\[
 R^\ell\longrightarrow\bigoplus_{\{i,j\}\in E}R/(y_i-y_j),\qquad
 (h_i)_i\longmapsto\bigl(h_i-h_j\bmod(y_i-y_j)\bigr)_{\{i,j\}\in E}.
\]

Since $S$ is free, hence flat, over $R$, tensoring with $S$ preserves
the kernel of this map; surjectivity of the map is not required.
For each edge $\{i,j\}\in E$, there is a canonical isomorphism
\[
 S\otimes_RR/(y_i-y_j)\simeq S/(x_i^r-x_j^r),
\]
under which the induced map sends $(g_i)_i\in S^\ell$ to
$\bigl(g_i-g_j\bmod(x_i^r-x_j^r)\bigr)_{\{i,j\}\in E}$. Therefore
$S\otimes_RD_R(\A(G))$ identifies with
\[
 \{(g_i)_i\in S^\ell:g_i-g_j\in(x_i^r-x_j^r)
                          \text{ for each }\{i,j\}\in E\}.
\]

The $S$-linear map $(g_i)_i\mapsto\sum_{i=1}^\ell x_i g_i\partial_{x_i}$ is
injective since each $x_i$ is a nonzero divisor in $S$, and
Lemma~\ref{lem:coefficient} shows that its image is precisely $D_S(\M(G,r))$.
Composing these identifications yields the $S$-module isomorphism
\eqref{eq:Phi}. In particular, it respects the tensor relation
$s\varphi_r(b)\otimes\eps=s\otimes b\eps$ for $b\in R$, since
$\varphi_r(b)=b(x^r)$ and the $i$th coefficient on both sides becomes
$s\,b(x^r)x_i h_i(x^r)$.

Finally, under $\varphi_r$, each monomial $y^b$ of degree $d$ maps to $x^{rb}$ of
degree $rd$, and multiplication by $x_i$ increases the degree by $1$, giving
total degree $rd+1$.
\end{proof}

The inverse isomorphism $\Phi_{G,r}^{-1}$ can also be written explicitly.
Given $\theta=\sum_{i=1}^\ell f_i\partial_{x_i}\in D_S(\M(G,r))$, set
$g_i=f_i/x_i\in S$ and expand $g_i$ in the free $R$-basis
\eqref{eq:free-extension} of $S$:
\[
 g_i=\sum_{a\in\{0,\ldots,r-1\}^\ell}x^a h_{a,i}(x^r).
\]
For each edge $\{i,j\}\in E$, expand the divisibility relation
$g_i-g_j=(x_i^r-x_j^r)q_{ij}$ in the same basis. Comparing coefficients of
$x^a$ yields
\[
 h_{a,i}(y)-h_{a,j}(y)=(y_i-y_j)q_{a,ij}(y).
\]
Hence $\eps_a=\sum_{i=1}^\ell h_{a,i}\partial_{y_i}$ lies in $D_R(\A(G))$ for
every $a\in\{0,\ldots,r-1\}^\ell$, and
\begin{equation}\label{eq:inverse}
 \Phi_{G,r}^{-1}(\theta)=\sum_{a\in\{0,\ldots,r-1\}^\ell}x^a\otimes\eps_a,
 \qquad
 \theta=\sum_{a\in\{0,\ldots,r-1\}^\ell}x^a\Phi_{G,r}(1\otimes\eps_a).
\end{equation}
Thus \eqref{eq:inverse} expresses an arbitrary element of $D_S(\M(G,r))$
as an $S$-linear combination of images of derivations in $D_R(\A(G))$;
its coefficients need not lie in the subring $\K[x_1^r,\ldots,x_\ell^r]$.

\begin{remark}
The isomorphism $\Phi_{G,r}$ is defined by extension of scalars on
coefficient modules followed by multiplication of the $i$th coefficient
by $x_i$. It is distinct from the usual pullback of vector fields.
With the polynomial-degree convention, its degree transformation is
$d\mapsto rd+1$.
\end{remark}

\begin{corollary}[The complete-graph basis]\label{cor:complete}
The module $D_S(\M(K_\ell,r))$ has a free $S$-basis given by
\[
 \theta_1,\theta_{r+1},\ldots,\theta_{r(\ell-1)+1}.
\]
\end{corollary}
\begin{proof}
Applying $\Phi_{K_\ell,r}$ to the Vandermonde basis
$\eps_0,\ldots,\eps_{\ell-1}$ of $D_R(\A(K_\ell))$ yields the stated
derivations. Alternatively, their coefficient determinant is
\[
 \det(x_i^{rm+1})_{1\le i\le\ell,\ 0\le m\le\ell-1}
 =\left(\prod_{i=1}^\ell x_i\right)\prod_{1\le i<j\le\ell}(x_j^r-x_i^r),
\]
so Saito's criterion applies directly.
\end{proof}

\subsection{Separator-based generators and descending chains}
For a pair $(U,T)$ satisfying $U\cap T=\varnothing$ and
$N_G(U)\subseteq T$, define
\begin{equation}\label{eq:monomial-sep}
 \theta_U^{T,p,r}:=\Phi_{G,r}(1\otimes\eps_U^{T,p})
 =\sum_{i\in U}x_i\prod_{t\in T}(x_i^r-x_t^r)
       p(x_1^r,\ldots,x_\ell^r;x_i^r)\partial_{x_i}.
\end{equation}
Write $\theta_U^{T,r}=\theta_U^{T,1,r}$. By
Lemma~\ref{lem:separator-log} and Theorem~\ref{thm:basechange}, these
derivations lie in $D_S(\M(G,r))$, and $\theta_U^{T,r}$ has degree
$r|T|+1$. We refer to them as the separator-based derivations of
$\M(G,r)$.

A direct verification of logarithmicity is as follows. Set
\[
 F(Z)=Z\prod_{t\in T}(Z^r-x_t^r)\,
                         p(x_1^r,\ldots,x_\ell^r;Z^r).
\]
Whenever $\lambda^r=1$, we have $F(\lambda Z)=\lambda F(Z)$. For an edge
$\{i,j\}\in E$ with both endpoints in $U$,
$\theta_U^{T,p,r}(x_i-\lambda x_j)=F(x_i)-\lambda F(x_j)$, which vanishes
upon substituting $x_i=\lambda x_j$ and is therefore divisible by
$x_i-\lambda x_j$. If $i\in U$ and $j\notin U$, then $j\in T$, so $F(x_i)$
contains the factor $x_i^r-x_j^r$, which is divisible by $x_i-\lambda x_j$.
If neither endpoint lies in $U$, the image is zero. Finally, logarithmicity
along the coordinate hyperplanes $x_i=0$ follows from the factor $x_i$.

\begin{theorem}[Separator-based generation]\label{thm:infinite}
For a connected graph $G$,
\[
 D_S(\M(G,r))=
 \left\langle\theta_{rm+1},\theta_C^{T,p,r}:
 \begin{array}{l}m\ge0,\ T\in\Sep(G),\\
 C\in\comp(T),\ p\in R[z]\end{array}\right\rangle_S.
\]
\end{theorem}
\begin{proof}
By \eqref{eq:inverse}, every derivation in $D_S(\M(G,r))$ is a finite
$S$-linear combination of lifts $\Phi_{G,r}(1\otimes\eps)$ with
$\eps\in D_R(\A(G))$. Theorem~\ref{thm:graphic-input} expresses each such
$\eps$ as an $R$-linear combination of the derivations $\eps_m$ and
$\eps_C^{T,p}$. Applying $\Phi_{G,r}$ and
using
\[
 \Phi_{G,r}(1\otimes\eps_m)=\theta_{rm+1},\qquad
 \Phi_{G,r}(1\otimes\eps_C^{T,p})=\theta_C^{T,p,r},
\]
together with $\Phi_{G,r}(1\otimes b\eps)=b(x^r)\Phi_{G,r}(1\otimes\eps)$
for $b\in R$, shows that the displayed family generates $D_S(\M(G,r))$ over $S$.
Conversely, every element in this family is logarithmic by
the definition \eqref{eq:monomial-sep}.
\end{proof}

\begin{theorem}[Finite generators for a graphic monomial arrangement]\label{thm:finite}
Let $G$ be connected and noncomplete, with $\kappa=\kappa(G)$.
Choose the descending chains used in Theorem~\ref{thm:graphic-finite}.
Then
\begin{equation}\label{eq:finite-generators}
 \mathcal B_{G,r}=
 \{\theta_{rm+1}:0\le m<\kappa\}\cup
 \bigcup_{\substack{T\in\Sep(G)\\C\in\comp(T)}}
       \{\theta_{C_i}^{T_i,r}:1\le i\le |C|\}
\end{equation}
is a finite homogeneous generating set of $D_S(\M(G,r))$.
For $G=K_\ell$, the basis of Corollary~\ref{cor:complete} is a finite
generating set.
\end{theorem}
\begin{proof}
The family \eqref{eq:finite-generators} is precisely the image of
$1\otimes\mathcal E_G$ under $\Phi_{G,r}$. It therefore generates by
Theorems~\ref{thm:graphic-finite} and~\ref{thm:basechange}.
In particular, Lemma~\ref{lem:chain} transfers to $S$: the derivations
$\theta_{C_i}^{T_i,r}$ generate $\theta_C^{T,p,r}$ for every $p\in R[z]$.
The complete-graph case is Corollary~\ref{cor:complete}.
\end{proof}

The initial derivations in \eqref{eq:finite-generators} have degrees
$1,r+1,\ldots,r(\kappa-1)+1$. No assertion of minimality is needed for
this construction or for its application to $q$-deformations below.

\begin{example}[A basis for the three-vertex path]\label{ex:path}
Let $P_3$ be the three-vertex path with edges $\{1,2\}$ and $\{2,3\}$. Its
unique minimal separator is $T=\{2\}$, with connected components $\{1\}$ and
$\{3\}$. Define
\[
 \delta_1=x_1(x_1^r-x_2^r)\partial_{x_1},\qquad
 \delta_3=x_3(x_3^r-x_2^r)\partial_{x_3}.
\]
Since $\kappa(P_3)=1$, Theorem~\ref{thm:finite} shows that
$\{\theta_1,\delta_1,\delta_3\}$ generates $D_S(\M(P_3,r))$. Moreover,
all three derivations are logarithmic by \eqref{eq:monomial-sep}, and
their coefficient determinant is
\[
 \det\begin{pmatrix}
 x_1&x_1(x_1^r-x_2^r)&0\\
 x_2&0&0\\
 x_3&0&x_3(x_3^r-x_2^r)
 \end{pmatrix}
 =-x_1x_2x_3(x_1^r-x_2^r)(x_3^r-x_2^r)
 =\pm Q(\M(P_3,r)).
\]
By Saito's criterion, $\{\theta_1,\delta_1,\delta_3\}$ is a free $S$-basis
(and hence a minimal homogeneous generating set) of $D_S(\M(P_3,r))$, so
\[
 D_S(\M(P_3,r))=S\theta_1\oplus S\delta_1\oplus S\delta_3,\qquad
 \exp\M(P_3,r)=(1,r+1,r+1).
\]
This also follows by applying Theorem~\ref{thm:basechange} to a free
basis of $D_R(\A(P_3))$ with degrees $(0,1,1)$.
\end{example}

\subsection{Connectivity and low-degree derivations}
We use the following result of M\"uhlherr to describe the homogeneous
components below the first separator degree.

\begin{proposition}[{\cite[Proposition~3.2]{Muhlherr25}}]\label{prop:graphic-low}
If $G$ is $k$-connected, then
$D_R(\A(G))_{<k}=D_R(\A(K_\ell))_{<k}$.
\end{proposition}

\begin{theorem}[Connectivity and low-degree derivations]\label{thm:low}
If $G$ is $k$-connected, then
\[
 D_S(\M(G,r))_{<rk+1}=D_S(\M(K_\ell,r))_{<rk+1}.
\]
Moreover, for every $d<rk+1$, the degree-$d$ homogeneous component is given by
\begin{equation}\label{eq:low-explicit}
 D_S(\M(G,r))_d=\sum_{m=0}^{k-1}S_{d-(rm+1)}\theta_{rm+1}.
\end{equation}
\end{theorem}
\begin{proof}
Let $\theta=\sum_{i=1}^\ell x_i g_i\partial_{x_i}\in D_S(\M(G,r))_d$ be
homogeneous of degree $d<rk+1$. Using \eqref{eq:free-extension}, expand
$(g_i)_i$ uniquely as
\[
 (g_i)_i=\sum_{a\in\{0,\ldots,r-1\}^\ell}
                           x^a(h_{a,i}(x^r))_i.
\]
As shown in \eqref{eq:inverse}, each derivation
$\eps_a=\sum_{i=1}^\ell h_{a,i}(y)\partial_{y_i}$ belongs to $D_R(\A(G))$.
Since every nonzero $g_i$ is homogeneous of degree $d-1$ and $x^a$ has degree
$|a|$, each nonzero $\eps_a$ is homogeneous of degree
\[
 e_a=\frac{d-1-|a|}{r}\in\mathbb Z_{\ge0}.
\]
The inequality $d<rk+1$ gives $re_a+|a|=d-1<rk$, and hence $e_a<k$.
Proposition~\ref{prop:graphic-low} therefore implies
$\eps_a\in D_R(\A(K_\ell))$, so $\theta\in D_S(\M(K_\ell,r))$ by
\eqref{eq:inverse} and Theorem~\ref{thm:basechange}. The reverse inclusion
$D_S(\M(K_\ell,r))\subseteq D_S(\M(G,r))$ follows since $\M(G,r)$ is a
subarrangement of $\M(K_\ell,r)$. Applying Theorem~\ref{thm:basechange}
to the Vandermonde basis gives the homogeneous basis
$\theta_1,\theta_{r+1},\ldots,\theta_{r(\ell-1)+1}$ of
$D_S(\M(K_\ell,r))$. The coefficient of $\theta_{rm+1}$ in a
degree-$d$ derivation has degree $d-(rm+1)$, which is negative whenever
$m\ge k$; this yields \eqref{eq:low-explicit}.
\end{proof}

\section{Minimality and degree bounds for graphic monomial arrangements}\label{sec:monomial-invariants}
Throughout this section, let $r\ge1$ and assume that $\K$ contains a
primitive $r$th root of unity. We show that the base-change isomorphism
preserves minimal homogeneous generating sets and apply this property to
bound the highest degree in the derivation degree sequence of a graphic
monomial arrangement.

\subsection{Minimal homogeneous generating sets}

\begin{theorem}[Preservation of minimality]\label{thm:minimality}
A homogeneous generating set $\mathcal B$ of $D_R(\A(G))$ is minimal if and
only if $\Phi_{G,r}(1\otimes\mathcal B)$ is a minimal homogeneous generating
set of $D_S(\M(G,r))$. If the generator degrees of $\mathcal B$ form the
multiset $(d_1,\ldots,d_N)$, then those of $\Phi_{G,r}(1\otimes\mathcal B)$
form the multiset $(rd_1+1,\ldots,rd_N+1)$.
\end{theorem}
\begin{proof}
Using Theorem~\ref{thm:basechange} and the identification
$S/\mathfrak m_S\simeq\K\simeq R/\mathfrak m_R$, we obtain canonical
$\K$-vector space isomorphisms
\begin{align*}
 D_S(\M(G,r))/\mathfrak m_SD_S(\M(G,r))
 &\simeq(S/\mathfrak m_S)\otimes_R D_R(\A(G))\\
 &\simeq D_R(\A(G))/\mathfrak m_RD_R(\A(G)),
\end{align*}
which send the residue classes of $\mathcal B$ to those of
$\Phi_{G,r}(1\otimes\mathcal B)$. By the graded Nakayama lemma, one set of
residue classes is a $\K$-basis if and only if the other is, proving
minimality in both directions. The degree assertion follows from
Theorem~\ref{thm:basechange}.
\end{proof}

Preservation of irredundancy also follows directly from
\eqref{eq:free-extension}. Let $\{\xi_i\}$ be a generating set of
$D_R(\A(G))$ and suppose that, for some $j$,
\[
 \Phi_{G,r}(1\otimes\xi_j)
     =\sum_{i\ne j}s_i\Phi_{G,r}(1\otimes\xi_i),\qquad s_i\in S.
\]
Expanding each coefficient as $s_i=\sum_{a\in\{0,\ldots,r-1\}^\ell}x^a b_{a,i}(x^r)$
and comparing the $a=0$ components in the direct sum decomposition
$S\otimes_RD_R(\A(G))=\bigoplus_a x^a\otimes D_R(\A(G))$ gives
\[
 \xi_j=\sum_{i\ne j}b_{0,i}(y)\xi_i.
\]
Thus $\xi_j$ is redundant over $R$. Conversely, any $R$-linear
relation among the $\xi_i$ lifts via $\Phi_{G,r}$ to an $S$-linear relation.
In the quotient argument above, the $R$-module structure on
$S/\mathfrak m_S=\K$ factors through $R/\mathfrak m_R$, since every
$y_i$ acts as zero. Thus the argument does not require
$\varphi_r(\mathfrak m_R)S=(x_1^r,\ldots,x_\ell^r)$ to equal
$\mathfrak m_S$.

\subsection{Derivation degree sequences and highest degrees}
Throughout this subsection, $G$ is connected unless otherwise specified.

Following \cite{Wakefield19,Muhlherr25}, the \emph{derivation degree
sequence} of an arrangement is the nondecreasing sequence of polynomial
degrees in a minimal homogeneous generating set of its derivation module.
The sequence is independent of the choice of that generating set, since
its multiplicities are the dimensions of the homogeneous components of
$D_P(\A)/\mathfrak m_PD_P(\A)$.
Write $d_{\max}(G)$ for the highest degree in the derivation degree
sequence of $\A(G)$, equivalently the largest degree in a minimal
homogeneous generating set of $D_R(\A(G))$, and $d_{\max}^{\mathrm{mon}}(G,r)$ for the
corresponding invariant of $D_S(\M(G,r))$. Theorem~\ref{thm:minimality}
gives
\begin{equation}\label{eq:max-transform}
 d_{\max}^{\mathrm{mon}}(G,r)=r\,d_{\max}(G)+1.
\end{equation}
We recall the following lower bound for graphic arrangements.

\begin{proposition}[{\cite[Corollary~4.11 and Proposition~4.13]{Muhlherr25}}]\label{prop:lower}
For every connected graph $G$,
\[
 d_{\max}(G)\ge\max\{c(G)-1,t_{\max}(G)\}.
\]
\end{proposition}

\begin{theorem}[Universal degree bounds]\label{thm:bounds}
For a connected graph $G$ on $\ell$ vertices, $d_{\max}(G)\le\ell-1$ and
\begin{equation}\label{eq:correct-bounds}
 1+r\max\{c(G)-1,t_{\max}(G)\}
 \le d_{\max}^{\mathrm{mon}}(G,r)\le1+r(\ell-1).
\end{equation}
Furthermore, if $G$ is noncomplete and equipped with fixed chains as in
Theorem~\ref{thm:finite}, then
\[
 d_{\max}^{\mathrm{mon}}(G,r)\le1+r\max\left(\{\kappa(G)-1\}\cup
   \{|T_i|:(T_i,C_i)\text{ occurs in a chosen chain}\}\right).
\]
\end{theorem}
\begin{proof}
The lower bound in \eqref{eq:correct-bounds} follows directly from
Proposition~\ref{prop:lower} and \eqref{eq:max-transform}. For a noncomplete
graph $G$, the degrees of the generators in \eqref{eq:graphic-finite}
are bounded above by
$\max\bigl(\{\kappa(G)-1\}\cup\{|T_i|\}\bigr)$. Since $C_i\ne\varnothing$
and $T_i\cap C_i=\varnothing$, we have $|T_i|\le\ell-1$ for every chain
step. Passing from a finite homogeneous generating set to a minimal one
cannot increase the maximum generator degree, so $d_{\max}(G)\le\ell-1$.
Equation~\eqref{eq:max-transform} then gives both monomial upper bounds.
For $G=K_\ell$, the graphic upper bound follows from the Vandermonde basis,
and the monomial bound follows from Corollary~\ref{cor:complete}.
\end{proof}

\section{Relative syzygies and generators for \texorpdfstring{$q$}{q}-deformations}\label{sec:q}
\subsection{The additional hyperplanes}
In this section, let \(q\) be a prime power and specialize to
\(\K=\F_q\) and \(r=q-1\). Keep \(R=\K[y_1,\ldots,y_\ell]\) and
\(S=\K[x_1,\ldots,x_\ell]\), together with our previous notation and
polynomial-degree convention. The graphic monomial subarrangement is
\begin{equation}\label{eq:B}
 \mathcal B=\M(G,q-1).
\end{equation}
The \(q\)-deformation of a graphic arrangement introduced in
\cite[Definition~1]{NTUY26} is
\begin{equation}\label{eq:Aq}
 \A_G^q=
 \left\{\ker\!\left(\sum_{i\in W}a_ix_i\right):
  \varnothing\ne W\subseteq[\ell]\text{ is a clique},\
  a_i\in \K^\times\right\}.
\end{equation}
Recall that a clique is a vertex subset in which every two distinct vertices
are adjacent; singletons count as cliques. The support of a linear form is
the set of vertices whose coefficients are nonzero. Requiring all coefficients \(a_i\)
in \eqref{eq:Aq} to be nonzero is equivalent to allowing zero coefficients on
a larger clique, since the nonzero support of any such linear form is again
a clique. Duplicate hyperplanes are counted only once.

For a singleton support \(\{i\}\), \eqref{eq:Aq} yields the coordinate
hyperplane \(\ker x_i\). For a two-element support \(\{i,j\}\in E\),
dividing by \(a_i\) yields \(\ker(x_i-\lambda x_j)\) for some
\(\lambda\in \K^\times\). Since \(\K^\times=\F_q^\times\) consists of the
\((q-1)\)th roots of unity, it follows that \(\mathcal B\subseteq\A_G^q\).
Choose one defining linear form for each remaining hyperplane:
\[
 \A_G^q\setminus\mathcal B
   =\{\ker\alpha_1,\ldots,\ker\alpha_t\}.
\]
Each \(\alpha_a\) has a clique support of cardinality at least three.

For each clique \(W=\{i_1<\cdots<i_m\}\) of \(G\) with \(m\ge3\), choose the
normalized linear forms
\begin{equation}\label{eq:normalized}
 x_{i_1}+a_2x_{i_2}+\cdots+a_mx_{i_m},
 \qquad (a_2,\ldots,a_m)\in(\K^\times)^{m-1}.
\end{equation}
Every hyperplane in \(\A_G^q\) with support \(W\) has a unique representative
in this list, obtained by dividing a defining linear form by its first
nonzero coefficient, and hyperplanes with distinct supports are distinct.
Hence the number of added hyperplane conditions is
\[
 t=\sum_{\substack{W\text{ a clique of }G\\|W|\ge3}}(q-1)^{|W|-1},
\]
which is the number of rows of the matrix used below.

For chordal graphs, \cite[Theorem~27]{NTUY26} gives explicit free bases
for $D_S(\A_G^q)$. Our construction uses relative syzygies to obtain
finite generating sets without a chordality assumption.

\subsection{Adding logarithmic conditions by relative syzygies}
We first describe the construction for arbitrary central arrangements
$\mathcal B\subseteq\A$ over a field $\K$. Suppose
$D_S(\mathcal B)=\sum_{j=1}^s S\beta_j$ and write
$\A\setminus\mathcal B=\{\ker\alpha_1,\ldots,\ker\alpha_t\}$.
An expression $\theta=\sum_j u_j\beta_j$ already satisfies the
logarithmic conditions along $\mathcal B$. It lies in $D_S(\A)$ exactly
when
\[
 \sum_{j=1}^s u_j\beta_j(\alpha_a)\equiv0\pmod{\alpha_a}
 \qquad(1\le a\le t).
\]
Thus the permissible coefficient vectors form the kernel of the map
\[
 \Psi:S^s\longrightarrow\bigoplus_{a=1}^t S/(\alpha_a),\qquad
 u\longmapsto
 \left(\sum_j u_j\beta_j(\alpha_a)\bmod\alpha_a\right)_{a=1}^t.
\]
This kernel is the module of relative column syzygies of
$M=(\beta_j(\alpha_a))_{a,j}$ modulo
$\Delta=\diag(\alpha_1,\ldots,\alpha_t)$. Introducing one auxiliary
coefficient $v_a$ for each congruence replaces these quotient-module
conditions by polynomial equations. Set
\begin{equation}\label{eq:F}
 F=[\,M\mid-\Delta\,]:S^{s+t}\longrightarrow S^t,
 \qquad K=\ker_S F.
\end{equation}
Projection $(u,v)\mapsto u$ identifies $K$ with $\ker\Psi$: each
$u\in\ker\Psi$ has a unique $v$, since each $\alpha_a$ is nonzero and
$S$ is an integral domain. In particular, $K$ is an ordinary polynomial
syzygy module, to which standard module Gr\"obner basis methods apply.

This is the relative syzygy method of Barakat and Cuntz
\cite[\S6.1, equation (6.1)]{BC12}, applied to generators of an
intermediate derivation module. To compare the matrices, let
$J_{ai}=\partial_{x_i}(\alpha_a)$, and let $B_\beta$ be the
$\ell\times s$ matrix whose columns are the coefficients of the
$\beta_j$. In the standard coordinates of $\Der_\K(S)$, their system
is $Jc-\Delta v=0$ in column notation. Substituting $c=B_\beta u$
gives $M=JB_\beta$ and hence \eqref{eq:F}. Transposition accounts for
their row convention, and changing the sign of the auxiliary vector
accounts for the sign of $\Delta$. The following proposition establishes
the construction for an arbitrary generating set of $D_S(\mathcal B)$.

\begin{proposition}[Adding hyperplane conditions]\label{prop:general}
Let \(S=\K[x_1,\ldots,x_\ell]\) over any field \(\K\), let
\(\mathcal B\subseteq\A\) be central arrangements, and suppose
\(D_S(\mathcal B)=\sum_{j=1}^{s}S\beta_j\).
Write
\(\A\setminus\mathcal B=\{\ker\alpha_1,\ldots,\ker\alpha_t\}\).
For $F$ and $K$ in \eqref{eq:F}, the map
\begin{equation}\label{eq:pi}
 \pi:K\longrightarrow D_S(\A),\qquad
 (u,v)\longmapsto\sum_{j=1}^{s}u_j\beta_j
\end{equation}
is a well-defined surjective \(S\)-linear map.
\end{proposition}
\begin{proof}
For \(u\in S^s\) and \(v\in S^t\), we have
\[
 (u,v)\in K
 \quad\Longleftrightarrow\quad
 \sum_{j=1}^{s}u_j\beta_j(\alpha_a)=\alpha_av_a
          \quad(1\le a\le t).
\]
By the \(S\)-module structure on \(\Der_\K(S)\), an \(S\)-linear combination
\(\sum_{j=1}^s u_j\beta_j\) acts on a polynomial \(f\in S\) by
\(\sum_{j=1}^s u_j\beta_j(f)\), with no derivatives of the coefficients
\(u_j\) appearing.

Let \((u,v)\in K\) and set \(\gamma=\sum_{j=1}^s u_j\beta_j\).
Since $D_S(\mathcal B)$ is an $S$-submodule of $\Der_\K(S)$,
$\gamma\in D_S(\mathcal B)$. For each additional hyperplane
\(\ker\alpha_a\), the kernel condition gives
\(\gamma(\alpha_a)=\alpha_av_a\in\alpha_aS\). Hence \(\gamma\in D_S(\A)\).
Thus \(\pi\) is well-defined and \(S\)-linear by
\eqref{eq:pi}.

To prove surjectivity, let \(\theta\in D_S(\A)\).
Since \(\mathcal B\subseteq\A\), we have
\(D_S(\A)\subseteq D_S(\mathcal B)\), so \(\theta=\sum_{j=1}^s u_j\beta_j\)
for some \(u\in S^s\). Moreover, for each \(1\le a\le t\), membership of
\(\theta\) in \(D_S(\A)\) provides an element \(v_a\in S\) such that
\(\theta(\alpha_a)=\alpha_av_a\). Thus \((u,v)\in K\) and
\(\pi(u,v)=\theta\). The argument requires only the existence of \(u\).

Finally, suppose \(K=\sum_{\nu=1}^N Sz^{(\nu)}\). For any \(\theta\in D_S(\A)\),
choose \((u,v)\in K\) with \(\pi(u,v)=\theta\) and write
\((u,v)=\sum_{\nu=1}^N a_\nu z^{(\nu)}\) with \(a_\nu\in S\). Projecting
onto the first \(s\) coordinates gives \(u_j=\sum_{\nu=1}^N a_\nu u_j^{(\nu)}\)
for each \(j\), whence
\[
 \theta=\sum_{j=1}^s u_j\beta_j
       =\sum_{\nu=1}^N a_\nu\left(\sum_{j=1}^s u_j^{(\nu)}\beta_j\right)
       =\sum_{\nu=1}^N a_\nu\gamma_\nu.
\]
Combined with \(\gamma_\nu=\pi(z^{(\nu)})\in D_S(\A)\), this proves
\(D_S(\A)=\sum_{\nu=1}^N S\gamma_\nu\).
\end{proof}

\subsection{Finite generating sets for the $q$-deformation}
We now apply Proposition~\ref{prop:general} over $\F_q$, with
$\mathcal B=\M(G,q-1)$ and $\A=\A_G^q$.

\begin{theorem}[Finite generators for the \(q\)-deformation]\label{thm:main}
Let \(\xi_1,\ldots,\xi_s\) generate \(D_R(\A(G))\), and write
\[
 \xi_j=\sum_{i=1}^{\ell}h_{ij}(y)\dd_{y_i},\qquad
 \beta_j=\sum_{i=1}^{\ell}x_i h_{ij}
         (x_1^{q-1},\ldots,x_\ell^{q-1})\dd_{x_i}.
\]
Let $F=[M\mid-\Delta]$ be the matrix \eqref{eq:F} for the added
hyperplanes $\A_G^q\setminus\mathcal B$, and put $K=\ker_S F$.
If \(z^{(1)},\ldots,z^{(N)}\) generate \(K\), write
\(z^{(\nu)}=(u^{(\nu)},v^{(\nu)})\in S^s\oplus S^t\).
Then
\begin{equation}\label{eq:output}
 D_S(\A_G^q)=\sum_{\nu=1}^{N}S\gamma_\nu,\qquad
 \gamma_\nu=\sum_{j=1}^{s}u_j^{(\nu)}\beta_j.
\end{equation}
Such a finite generating set of \(K\) always exists and can be computed
via polynomial module syzygies. Neither \(\xi_1,\ldots,\xi_s\) nor
\(\beta_1,\ldots,\beta_s\) need be a basis or a minimal generating set.
\end{theorem}
\begin{proof}
Theorem~\ref{thm:basechange} gives
$D_S(\mathcal B)=\sum_{j=1}^s S\beta_j$. Proposition~\ref{prop:general}
therefore applies to $\mathcal B\subseteq\A_G^q$ and proves
\eqref{eq:output}. Since $S$ is Noetherian, its submodule
$K\subseteq S^{s+t}$ is finitely generated. It can be computed as the
polynomial syzygy module of the columns of $F$.
\end{proof}

For a connected noncomplete graph, choose $\xi_1,\ldots,\xi_s$ to be
the family $\mathcal E_G$ of Theorem~\ref{thm:graphic-finite}; for a
complete graph, choose the Vandermonde basis. The normalized forms
\eqref{eq:normalized} determine all rows of $M$ explicitly: if
$\alpha_a=\sum_i c_{ai}x_i$, then
\[
 M_{aj}=\sum_{i=1}^{\ell}c_{ai}x_i
             h_{ij}(x_1^{q-1},\ldots,x_\ell^{q-1}).
\]
Theorem~\ref{thm:main} therefore reduces the construction of generators
of $D_S(\A_G^q)$ to a polynomial syzygy computation for the explicit
matrix $F$. The auxiliary coordinates represent the quotients
$\gamma(\alpha_a)/\alpha_a$; only the first $s$ coordinates are used
to form the derivations in \eqref{eq:output}.

\begin{remark}[Disconnected graphs]
The same construction applies to disconnected graphs. One first obtains
generators for each connected component and extends them to $R$.
More explicitly, if $V_1,\ldots,V_b$ are the vertex sets of the
components and $R_j=\K[y_i:i\in V_j]$, then
\[
 D_R(\A(G))\simeq
 \bigoplus_{j=1}^b R\otimes_{R_j}D_{R_j}(\A(G[V_j])).
\]
This follows directly from the edge conditions, which involve only
variables in a single component. For an isolated vertex $i$, its summand
is $R\partial_{y_i}$. The proof of Theorem~\ref{thm:basechange} does
not use connectedness, so its image contributes $Sx_i\partial_{x_i}$
to the monomial derivation module, as required.
\end{remark}

\begin{remark}[Polynomial vs.\ fraction-field syzygies]
All syzygies are computed over the polynomial ring $S$.
A basis of the kernel over its fraction field need not yield polynomial
generators after denominators are cleared. For example, for $[x\ y\ z]$
the vectors $(-y,x,0)$ and $(-z,0,x)$ span the fraction-field kernel,
but their $S$-span does not contain the polynomial syzygy $(0,z,-y)$.
\end{remark}

\begin{remark}[Triangle-free graphs and scaling invariance]
If $t=0$, then $F\colon S^s\to0$ and $K=S^s$, so
\eqref{eq:output} recovers the original generating set
$\beta_1,\ldots,\beta_s$. This occurs if and only if $G$ is triangle-free,
since every triangle produces at least one form of support size three.
For an isolated vertex, the coordinate hyperplane already belongs to
$\mathcal B$ and introduces no additional condition. The construction is
independent of the choice of defining forms: rescaling $\alpha_a$ by an
element of $\K^\times$ multiplies both sides of
$\sum_{j=1}^s u_j\beta_j(\alpha_a)=\alpha_av_a$ by the same scalar.
\end{remark}

\subsection{An example: \texorpdfstring{\(G=K_3\) and \(q=2\)}{G=K3 and q=2}}
Write \(S=\F_2[x,y,z]\). The subarrangement \(\mathcal B=\M(K_3,1)\)
consists of the six hyperplanes defined by
\[
 x,\quad y,\quad z,\quad x+y,\quad x+z,\quad y+z.
\]
The only remaining hyperplane in \(\A_{K_3}^2\) has defining linear form
\(\alpha=x+y+z\). Consider the three derivations
\[
 \beta_1=x\dd_x+y\dd_y+z\dd_z,\quad
 \beta_2=x^2\dd_x+y^2\dd_y+z^2\dd_z,\quad
 \beta_3=x^3\dd_x+y^3\dd_y+z^3\dd_z.
\]
Each $\beta_j$ lies in $D_S(\mathcal B)$: in characteristic two,
$u^n+v^n=u^n-v^n$ is divisible by $u+v$, and each coefficient of
$\beta_j$ is divisible by the corresponding coordinate variable.
Their coefficient determinant is the Vandermonde product
\[
 \det\begin{pmatrix}x&x^2&x^3\\y&y^2&y^3\\z&z^2&z^3\end{pmatrix}
   =xyz(x+y)(x+z)(y+z)=Q(\mathcal B).
\]
Saito's criterion implies that \(\{\beta_1,\beta_2,\beta_3\}\) is
a free basis of \(D_S(\mathcal B)\).

Set \(p_3=x^3+y^3+z^3\). Then
\[
 M=[\,\alpha\ \ \alpha^2\ \ p_3\,],\qquad
 F=[\,\alpha\ \ \alpha^2\ \ p_3\ \ -\alpha\,].
\]
A vector \((u_1,u_2,u_3;v)\in S^4\) belongs to \(K=\ker_S F\) if and only if
\begin{equation}\label{eq:example}
 \alpha u_1+\alpha^2u_2+p_3u_3-\alpha v=0.
\end{equation}
Reducing \eqref{eq:example} modulo \(\alpha\)—equivalently, substituting
\(z=x+y\)—in \(S/(\alpha)\simeq\F_2[x,y]\) yields
\[
 \overline{p_3}=x^3+y^3+(x+y)^3=xy(x+y)\ne0.
\]
Since \(S/(\alpha)\) is an integral domain, the relation
\(\overline{p_3}\,\overline{u_3}=0\) implies \(\overline{u_3}=0\). Hence
\(u_3=\alpha w\) for some \(w\in S\). Substituting \(u_3=\alpha w\) back
into \eqref{eq:example} and canceling the nonzero polynomial \(\alpha\) gives
\[
 v=u_1+\alpha u_2+p_3w.
\]
Consequently, every element of \(K\) admits a unique decomposition
\[
 (u_1,u_2,u_3;v)
 =u_1(1,0,0;1)+u_2(0,1,0;\alpha)+w(0,0,\alpha;p_3),
\]
which shows that the three vectors
\[
 k_1=(1,0,0;1),\qquad
 k_2=(0,1,0;\alpha),\qquad
 k_3=(0,0,\alpha;p_3)
\]
form a free \(S\)-basis of \(K\). Their projected derivations are
\[
 \gamma_1=\beta_1,\qquad
 \gamma_2=\beta_2,\qquad
 \gamma_3=\alpha\beta_3.
\]
Theorem~\ref{thm:main} guarantees that \(\{\gamma_1,\gamma_2,\gamma_3\}\)
generates \(D_S(\A_{K_3}^2)\). Moreover, their coefficient determinant is
\[
 \det(\gamma_1,\gamma_2,\gamma_3)
  =\alpha\,xyz(x+y)(x+z)(y+z)=Q(\A_{K_3}^2),
\]
so they form a free \(S\)-basis (and hence a minimal generating set) of
degrees \(1,2,4\).

These generators span the same module as the Frobenius basis
\(\{\beta_1,\beta_2,\Theta_4\}\) recalled in \cite[Section~1]{NTUY26}
for the arrangement of all hyperplanes in \(\F_2^3\), where
\(\Theta_4=x^4\dd_x+y^4\dd_y+z^4\dd_z\). Indeed, writing
\(e_2=xy+xz+yz\) and \(e_3=xyz\), evaluating the polynomial identity
\[
 (T+x)(T+y)(T+z)=T^3+\alpha T^2+e_2T+e_3
\]
at \(T=x,y,z\) and multiplying the resulting identities by \(x,y,z\),
respectively, gives
\[
 \Theta_4=\alpha\beta_3+e_2\beta_2+e_3\beta_1.
\]
Thus \(\{\beta_1,\beta_2,\Theta_4\}\) and
\(\{\beta_1,\beta_2,\alpha\beta_3\}\) span the same \(S\)-module.

\section{Minimal generators for \texorpdfstring{$q$}{q}-deformations}\label{sec:q-minimality}
Fix a prime power $q$, specialize to $\K=\F_q$ and $r=q-1$, and
return to the notation of Theorem~\ref{thm:main}, with
$S=\F_q[x_1,\ldots,x_\ell]$. Choose homogeneous graphic generators
$\xi_1,\ldots,\xi_s$ and let $\beta_1,\ldots,\beta_s$ be their images
under base change. The exact sequence and minimality criterion below
apply without assuming that this input is minimal. If the $\xi_j$ form
a minimal homogeneous generating set, then
Theorem~\ref{thm:minimality} ensures that the $\beta_j$ do as well.
Preservation of minimality in the remaining step, from $K$ to
$D_S(\A_G^q)$, requires a separate criterion.
Define the syzygy module of relations among \(\beta_1,\ldots,\beta_s\) by
\[
 \Syz_S(\beta)=\left\{u\in S^s:\sum_{j=1}^s u_j\beta_j=0\right\}.
\]
There is a short exact sequence of $S$-modules
\begin{equation}\label{eq:exact}
 0\longrightarrow\Syz_S(\beta)
   \xrightarrow{\,u\mapsto(u,0)\,}K
   \xrightarrow{\ \pi\ }D_S(\A_G^q)\longrightarrow0.
\end{equation}
Indeed, if \(u\in\Syz_S(\beta)\), then \(Mu=0\), so \((u,0)\in K\).
Conversely, if \((u,v)\in\ker\pi\), then
\(\alpha_av_a=\pi(u,v)(\alpha_a)=0\) for every \(1\le a\le t\). Since \(S\)
is an integral domain and each \(\alpha_a\) is nonzero, it follows that
\(v_a=0\) for all \(a\), and hence \(u\in\Syz_S(\beta)\). Together with the
surjectivity of \(\pi\) from Proposition~\ref{prop:general}, this proves
exactness of \eqref{eq:exact}. Thus $K$ records coefficient vectors
satisfying the added logarithmic conditions, while $\Syz_S(\beta)$
records coefficient vectors representing the zero derivation. Two
elements of $K$ have the same image under $\pi$ precisely when their
difference has the form $(u,0)$ with $u\in\Syz_S(\beta)$. Consequently,
\[
 D_S(\A_G^q)\simeq K/L,\qquad
 L=\{(u,0):u\in\Syz_S(\beta)\}.
\]
Unlike the base-change map, $\pi$ need not be an isomorphism. For an
arbitrary generating set of $K$, its projected family may contain zero
or redundant elements. The existence of nontrivial $S$-linear relations
alone does not imply redundancy: a minimal generating set of a nonfree
module also has such relations. If the $\beta_j$ form a free basis,
then $L=0$ and $\pi$ is an isomorphism.

Write $d_j$ for the polynomial degree of $\beta_j$.
Then each nonzero entry
$\beta_j(\alpha_a)$ is homogeneous of degree $d_j$.
To make \(F\) a homogeneous map of degree zero, we equip its
domain with the grading
\[
 \left(\bigoplus_{j=1}^{s}S(-d_j)\right)\oplus S(-1)^t
 \xrightarrow{\ F\ }S^t,
\]
where the standard generator of \(S(-d)\) is assigned degree \(d\). For a
homogeneous kernel element \(z=(u,v)\in K\) of total degree \(\delta\), each
nonzero component satisfies
\[
 \deg u_j=\delta-d_j,\qquad \deg v_a=\delta-1,
\]
and its image \(\gamma=\sum_{j=1}^s u_j\beta_j\) is homogeneous of degree
\(\delta\) whenever \(\gamma\ne0\). Thus a graded syzygy computation
produces homogeneous generators of \(D_S(\A_G^q)\), though it does not by
itself yield an a priori closed formula for their degrees.
For instance, in the $K_3$ example of Section~\ref{sec:q}, the input
degrees are $(1,2,3)$. The kernel vector $(0,0,\alpha;p_3)$ has total
degree $4$: its third coefficient has degree $4-3=1$, and its auxiliary
coefficient has degree $4-1=3$. Its image $\alpha\beta_3$ has degree $4$.

If $\beta_1,\ldots,\beta_s$ form a minimal homogeneous generating set,
then every relation among them has its coefficients in
$\mathfrak m_S$. This places $L$ in $\mathfrak m_S$ times the ambient
free coefficient module, but the containment alone does not establish
$L\subseteq\mathfrak m_S K$. Consequently, the base-change argument in
Theorem~\ref{thm:minimality} does not by itself prove preservation of
minimality under projection. The next proposition identifies the precise
obstruction: the image of $L$ in $K/\mathfrak m_S K$.

\begin{proposition}[Minimality after projection]\label{prop:q-minimality}
Equip $K$ with the grading above and let $L=\ker\pi$ as above.
Let $z^{(1)},\ldots,z^{(N)}$ be a minimal homogeneous generating set of
$K$. Then $\pi(z^{(1)}),\ldots,\pi(z^{(N)})$ is a minimal homogeneous
generating set of $D_S(\A_G^q)$ if and only if
\begin{equation}\label{eq:q-minimality}
 L\subseteq\mathfrak m_S K.
\end{equation}
In particular, if $\beta_1,\ldots,\beta_s$ form a free basis of
$D_S(\mathcal B)$, then projection preserves minimal homogeneous
generating sets of $K$.
\end{proposition}
\begin{proof}
By \eqref{eq:exact}, $D_S(\A_G^q)\simeq K/L$, and hence
\[
 D_S(\A_G^q)/\mathfrak m_S D_S(\A_G^q)
 \simeq K/(\mathfrak m_S K+L).
\]
The residue classes of the $z^{(\nu)}$ form a $\K$-basis of
$K/\mathfrak m_S K$. Their images form a basis of
$K/(\mathfrak m_S K+L)$ if and only if the natural quotient map between
these vector spaces is injective, which is equivalent to
\eqref{eq:q-minimality}. The graded Nakayama lemma proves the assertion.
If the $\beta_j$ form a free basis, then $L=0$.
\end{proof}

In general, a minimal homogeneous generating set of $D_S(\A_G^q)$ is
obtained by applying $\pi$
to homogeneous representatives of a $\K$-basis of
$K/(\mathfrak m_S K+L)$.

For a triangle-free graph, $t=0$ and the construction recovers the
monomial generating set. Hence minimal homogeneous graphic input yields
minimal homogeneous generators of $D_S(\A_G^q)$ in this case, by
Theorem~\ref{thm:minimality}. If $t>0$, minimality is governed by
Proposition~\ref{prop:q-minimality}.

\section{Concluding remarks}\label{sec:conclusion}
This paper passes from graphic arrangements to graphic monomial
arrangements via base change, and then to $q$-deformations via relative
syzygies. Base change preserves minimal homogeneous generating sets and
tracks their degrees explicitly. The relative syzygy step yields finite
homogeneous generating sets; Proposition~\ref{prop:q-minimality} gives
a criterion for a minimal homogeneous generating set of the kernel to
remain minimal after projection.

Several concrete problems remain for future work:
\begin{enumerate}
    \item Can separators and descending chains of $G$ be used to select
    a minimal generating set directly at the graphic level, prior to
    performing base change?
    \item For a fixed prime power $q$, which graphs $G$ satisfy
    $L\subseteq\mathfrak m_S K$ for every choice of minimal homogeneous
    graphic input generators? Can this condition be characterized
    combinatorially in terms of $G$?
    \item The relative syzygy construction does not yield a general
    formula for the derivation degree sequence of $\A_G^q$. How is this
    sequence determined by $G$ and $q$? Computations on specific graph
    families may clarify how clique supports and the field size affect
    generator degrees and relations.
\end{enumerate}

These questions connect graph theory with computational commutative
algebra: separators and clique supports determine the input, while
syzygies and graded resolutions describe the relations among the
generators. The base-change isomorphism offers a starting point for
comparing homological invariants of graphic and graphic monomial
arrangements. The generating-set construction also applies directly to
the finite-field arrangements associated with simplicial complexes in
\cite{Nian26}. Indeed, if $\Delta$ has $1$-skeleton $G$, its arrangement
contains $\M(G,q-1)$, and the remaining defining forms have supports
that are faces of cardinality at least three. Proposition~\ref{prop:general}
therefore applies to these additional forms. Further questions concern
how the face structure and $q$ determine minimal generators, degree
sequences, and homological invariants in this setting.

A second direction lies in algebraic statistics, where logarithmic
derivation modules are used to compute likelihood correspondences
\cite{KKMSW24}. Over fields of characteristic zero, the explicit
generators obtained here for graphic monomial arrangements provide input
for those computations. Analyzing the resulting likelihood equations may
clarify which features of $G$ and the parameter $r$ remain visible in
this setting.

\bibliographystyle{amsplain}
\bibliography{references}
\end{document}